\documentclass{article}
\usepackage[utf8]{inputenc}
\usepackage{graphicx} % Required for inserting images

\usepackage{amsfonts}
\usepackage{mathtools}
\usepackage{amsmath, amsthm, amsopn, amssymb, microtype}
\usepackage{mathrsfs} 
\usepackage[all,cmtip]{xy}
\usepackage{enumerate, tikz, etoolbox, intcalc, caption, subcaption, afterpage}
\usepackage[english]{babel}
\usepackage{enumitem}
\usepackage{csquotes}

\usepackage[colorlinks=true,urlcolor=blue,pdfborder={0 0 0}]{hyperref}
\hypersetup{linkcolor=[rgb]{0.8,0,0}}
\hypersetup{citecolor=[rgb]{0,0.6,0}}
\usepackage[nameinlink]{cleveref}

\newtheorem{theorem}{Theorem}[section]
\newtheorem{definition}[theorem]{Definition}
\newtheorem{lemma}[theorem]{Lemma}
\newtheorem{corollary}[theorem]{Corollary}
\newtheorem{question}[theorem]{Question}

\newtheorem{proposition}[theorem]{Proposition}
\newtheorem{remark}[theorem]{Remark}

\newtheorem{conjecture}[theorem]{Conjecture}

\usepackage[left=30mm, top=25mm, right=30mm, bottom=25mm]{geometry} 
\title{Representations of $\mathrm{Aut}(F_n)$ and the baby Wiegold conjecture}
\author{Liam Hanany}
\date{\today}

\begin{document}

\maketitle
\begin{abstract}
We prove the Formanek--Zelmanov--Lubotzky conjecture, asserting that under every finite-dimensional complex representation of $\mathrm{Aut}(F_n), n \geq 3$, the subgroup of inner automorphisms $\mathrm{Inn}(F_n)$ has virtually unipotent image. As a corollary, under any map $\mathrm{Aut}(F_n) \to \mathrm{Out}(F_m),$ the image of any inner automorphism has polynomially growing dynamics.
\end{abstract}

\section{Introduction}
Let $F_n$ denote the free group of rank $n.$ Consider the group $\mathrm{Aut}(F_n)$ of automorphisms of $F_n.$ The question of linearity of this group was extensively studied, and has received a complete answer in the literature. In their work, Dyer--Formanek--Grossman \cite{dyer1982linearity} proved that $\mathrm{Aut}(F_2)$ is linear if and only if the braid group $B_4$ is linear. This was later resolved positively by Krammer and Bigelow \cite{krammer2000braid}, \cite{bigelow2001braid}. Formanek and Procesi proved in their seminal work \cite{formanek1992automorphism} that $\mathrm{Aut}(F_n), n \geq 3$ are not linear.

In fact, Formanek and Procesi proved a stronger statement, namely that under every finite-dimensional representation $\rho: \mathrm{Aut}(F_n) \to \mathrm{GL}_d(\mathbb{K}),$ the image of any proper free factor in the subgroup of inner automorphisms $\mathrm{Inn}(F_n)$ is virtually solvable. In particular, the representation cannot be faithful. This theorem has inspired the following conjecture, see \cite[Conjecture 5.1]{gelander2024actions}, \cite[Conjecture 6.12]{lubotzky2011dynamics}

\begin{conjecture}[Formanek--Zelmanov, Lubotzky]
\label{conj: Formanek Zelmanov Lubotzky conjecture}
Let $n \geq 3$ and $\rho: \mathrm{Aut}(F_n) \to \mathrm{GL}_d(\mathbb{K})$ be a finite-dimensional representation. Then the image $\rho(\mathrm{Inn}(F_n))$ is virtually solvable.
\end{conjecture}

In a previous work, we have shown \cite[Corollary 5.3]{hanany2026relative} that this conjecture is equivalent to the stronger conjecture that the image $\rho(\mathrm{Inn}(F_n))$ is virtually unipotent. Further, we have shown \cite[Corollary 5.4, Theorem A.1]{hanany2026relative}, that the Formanek--Procesi result can be improved to virtual unipotence of the image of any proper free factor in the subgroup of inner automorphisms $\mathrm{Inn}(F_n).$ In this paper, our main result resolves Conjecture \ref{conj: Formanek Zelmanov Lubotzky conjecture} positively in characteristic zero.

\begin{theorem}
\label{thm: Representation Baby Wiegold}
Let $n \geq 3$ and $\rho: \mathrm{Aut}(F_n) \to \mathrm{GL}_d(\mathbb{C})$ be a finite-dimensional complex representation. Then the image $\rho(\mathrm{Inn}(F_n))$ is virtually unipotent.
\end{theorem}

A geometric corollary of this theorem is the following
\begin{corollary}
\label{cor: Inners are Polynomially Growing}
Let $n \geq 3$ and $\alpha: \mathrm{Aut}(F_n) \to \mathrm{Out}(F_m)$ be a homomorphism. Then for every inner automorphism $g \in \mathrm{Inn}(F_n),$ the image $\alpha(g) \in \mathrm{Out}(F_m)$ is a polynomially growing outer automorphism.
\end{corollary}

By \cite{bestvina1992train}, see also \cite{levitt2009counting}, the growth dynamics of an outer automorphism of a free group are either polynomial or exponential. In the similar setting of mapping class groups, mapping classes also have either polynomial or exponential growth, corresponding to the existence of a pseudo-Anosov component in their Nielsen--Thurston decomposition.

McMullen conjectured, see \cite{koberda2012asymptotic}, that every pseudo-Anosov mapping class acts on the homology of some cover of the surface as a matrix with an eigenvalue off the unit circle. This was proved by Liu \cite{liu2020virtual}. As a corollary, the same is also true of any mapping class with a pseudo-Anosov component, i.e. that has exponential growth.

In the setting of outer automorphisms of free groups, \cite{hadari2020homological}, Hadari proved an analogous statement to McMullen's conjecture for fully irreducible automorphisms. Following ideas from Dahmani--Hughes--Kudlinska--Touikan \cite{dahmani2025free}, and using the theorems of Liu and Hadari, we prove that the same holds for general exponentially growing free group automorphisms.
\begin{theorem}
\label{thm: McMullen conjecture for exponentially growing automorphisms}
Let $\varphi \in \mathrm{Out}(F_n)$ be an exponentially growing outer automorphism. Then there is a finite-index $\varphi$-preserved subgroup $H \leq F_n$, such that the action of $\varphi$ on $H$ has a homological eigenvalue off the unit circle.
\end{theorem}
Note that polynomially growing free group automorphisms have virtually unipotent homological action, and therefore Theorem \ref{thm: McMullen conjecture for exponentially growing automorphisms} gives a characterisation of exponentially growing outer automorphisms. Corollary \ref{cor: Inners are Polynomially Growing} follows directly from Theorems \ref{thm: Representation Baby Wiegold}, \ref{thm: McMullen conjecture for exponentially growing automorphisms} by considering the homological action on a characteristic finite-index subgroup of $F_n$ such that $\varphi(g)$ has an eigenvalue off the unit circle.

\begin{remark}
\label{rmk: maps between AutFn}
\begin{enumerate}
    \item There are plenty of examples of homomorphisms $\mathrm{Aut}(F_n) \to \mathrm{Out}(F_m).$ Two prominent examples are the quotient map $\mathrm{Aut}(F_n) \to \mathrm{Out}(F_n),$ and the embedding $\mathrm{Aut}(F_n) \to \mathrm{Out}(F_{n + 1}),$ where every automorphism acts trivially on the remaining basis element. We can then compose an embedding $\mathrm{Aut}(F_m) \to \mathrm{Out}(F_{m + 1})$ with various maps $\mathrm{Aut}(F_n) \to \mathrm{Aut}(F_m).$ For example, $\mathrm{Aut}(F_n)$ can act on a free group $F_m$ by acting simultaneously on several free factors in a free factor decomposition of $F_m.$ On each separate component, the action can either be trivial, or the action of $\mathrm{Aut}(F_n)$ on some finite-index characteristic subgroup of $F_n.$ Such maps have appeared in the literature, see for instance \cite{khramtsov2005endomorphisms}, \cite{bridson2012abelian}.
    \item For surface groups and mapping class groups, the situation is quite different. Let $\Sigma_{g, n}$ denote the genus $g$ surface with $n$ punctures. The Dehn--Nielsen--Baer theorem gives an isomorphism $\mathrm{Aut}(\pi_1(\Sigma_g)) \simeq \mathrm{MCG}(\Sigma_{g, 1})$. By Kra's construction \cite[Theorem 14.6]{farb2012primer}, the inner automorphism corresponding to a filling curve $\gamma$ on $\Sigma_g$ is pseudo-Anosov as a mapping class of the punctured surface $\Sigma_{g, 1}.$ In particular, it has exponentially growing dynamics. We may think of this as a map $\mathrm{Aut}(\pi_1(\Sigma_g)) \to \mathrm{Out}(\pi_1(\Sigma_{g, 1})) \simeq \mathrm{Out}(F_{2g}),$ sending an inner element to an exponentially growing outer automorphism.
\end{enumerate}
\end{remark}

Fixing a map $\mathrm{Aut}(F_n) \to \mathrm{Out}(F_m),$ Corollary \ref{cor: Inners are Polynomially Growing} implies that the images of inner automorphisms in $\mathrm{Inn}(F_n)$ are persistently polynomially growing.
\begin{definition}
    A free group automorphism $\varphi \in \mathrm{Out}(F_n)$ is called persistently polynomially growing, if for any $m \geq 2$, and any homomorphism $f: \mathrm{Out}(F_n) \to \mathrm{Out}(F_m),$ the image $f(\varphi)$ is polynomially growing.
\end{definition}

Using Corollary \ref{cor: Inners are Polynomially Growing} and the examples in Remark \ref{rmk: maps between AutFn}, we find examples of persistently polynomially growing outer automorphisms. The minimal such examples are in $\mathrm{Out}(F_4).$ It is then natural to ask which free group outer automorphisms are polynomially growing.

\begin{question}
    Is every polynomially growing $\varphi \in \mathrm{Out}(F_n), n \geq 4$ persistently polynomially growing?
\end{question}
\begin{remark}
\label{rmk: persistently polynomially growing}
\begin{enumerate}
    \item In $\mathrm{Out}(F_2)$ there are examples of polynomially growing outer automorphisms that are not persistently polynomially growing. Indeed, we note that given a group $\Gamma$ and a finite-index subgroup $\Gamma_0 \leq \Gamma$ of index $k$, one may induce a mapping $\Gamma_0 \to \mathrm{Aut}(F_m)$ to a map $\Gamma \to \mathrm{Aut}(F_{mk})$. This is similar to the induction of representations from finite-index subgroups, acting simultaneously on each of the $k$ free factors isomorphic to $F_m$, and permuting the factors via the action of $\Gamma$ on the finite set $\Gamma/\Gamma_0.$ A finite-index subgroup of $\mathrm{Out}(F_2)$ is free, generated by the two polynomially growing automorphisms $x, y \mapsto x, yx^2$ and $x, y \mapsto xy^2, y.$ Sending both of these generators to automorphisms in some $\mathrm{Aut}(F_m)$ with exponentially growing images in $\mathrm{Out}(F_m),$ we obtain plenty of counter-examples.
    \item Similar counter-examples also exist in the case of $\mathrm{Out}(F_3).$ Grunewald--Lubotzky \cite{grunewald2009linear} proved that the group $\mathrm{Out}(F_3)$ is large, i.e. virtually surjects a free group. One may show that a polynomially growing free automorphism can map to a basis element in this free quotient, and then induce mappings with exponentially growing images as in $\mathrm{Out}(F_2).$
    \item A similar statement for mapping class groups was proved by Bridson \cite[Remarks 2, part (3)]{bridson2010semisimple}. He shows that for every $g \geq 3,$ any finite-type surface $S,$ and any map $\alpha: \mathrm{MCG}(\Sigma_g) \to \mathrm{MCG}(S),$ the image of any root of a Dehn multitwist is the root of a Dehn multitwist.
\end{enumerate}
\end{remark}

One may think of Corollary \ref{cor: Inners are Polynomially Growing} as an obstruction on the possible maps between automorphism groups of free groups. The question of what possible maps can exist between these groups has been studied in the literature, see for instance \cite{bridson2003homomorphisms}, \cite{bridson2012abelian}, \cite{kielak2013outer}, \cite{baumeister2019smallest}. These papers use the structure of finite subgroups of $\mathrm{Out}(F_n), \mathrm{Aut}(F_n)$ to obstruct possible maps between these groups. In particular, their methods only apply to maps between the groups themselves, rather than allowing also maps between their finite-index subgroups. In this direction, the question of the commensurations of $\mathrm{Out}(F_n), \mathrm{Aut}(F_n)$ has also been studied, see \cite{farb2007commensurations}, \cite{bridson2024commensurations}, \cite{hensel2025rigidity}. Our Corollary \ref{cor: Inners are Polynomially Growing} is a geometric restriction on such maps, and can also be used to obtain restrictions on the possible maps between finite-index subgroups of $\mathrm{Aut}(F_n), \mathrm{Out}(F_m),$ by inducing maps as in Remark \ref{rmk: persistently polynomially growing}.

\subsection{Ideas in the proof of Theorem \ref{thm: Representation Baby Wiegold}}
Let $n \geq 3$ and $\rho: \mathrm{Aut}(F_n) \to \mathrm{GL}_d(\mathbb{C})$ be a finite-dimensional complex representation. The starting point of the proof is the result of Formanek--Procesi \cite{formanek1992automorphism}, and its extension given by \cite[Corollary 5.4, Theorem A.1]{hanany2026relative}, stating that the image under $\rho$ of a proper free factor of $\mathrm{Inn}(F_n)$ is virtually unipotent.

The proof then considers a free-by-free subgroup of $\mathrm{Aut}(F_n),$ which is the pullback of a free subgroup of $\mathrm{Out}(F_n),$ given by point-pushing in the mapping class group of the $n + 1$-punctured sphere. Equivalently said, this is the subgroup of the mapping class group of the $n + 2$-punctured sphere, pushing a pair of points and fixing the other $n$ points. We then prove that every representation of this group having virtually unipotent image on every proper free factor of the normal free subgroup, has virtually unipotent image on the full normal free subgroup.

This free-by-free subgroup is the fundamental group of an algebraic surface $X$, i.e. a four-dimensional smooth manifold, specifically the configuration space of a pair of points in the $n$-punctured sphere $\Sigma_{0, n}$. This algebraic surface has a natural structure of a fibration over $\Sigma_{0, n}$, with fibres isomorphic to $\Sigma_{0, n + 1}.$

A representation of $\pi_1(X)$ corresponds to a flat vector bundle $V$ on $X.$ We consider a compactification $\overline{X}$ of $X,$ such that the projection map of the fibration $X \to \mathbb{P}^1 - n\ \mathrm{pts}$ extends to a map $\overline{X} \to \mathbb{P}^1,$ with singular fibres above the $n$ extra points. The fundamental groups of the generic fibres of this fibration are the normal subgroup $F_n \simeq \mathrm{Inn}(F_n).$ The singular fibres will have fundamental group corresponding to proper free factors of $\mathrm{Inn}(F_n),$ and will therefore have virtually unipotent image. Using results of Mochizuki \cite{mochizuki2002asymptotic}, \cite{mochizuki2007twistor}, after passing to the quotient of the representation by its unipotent radical, we prove that the images of these free factors are finite. This will allow us to extend the bundle $V$ to a finite cover of the compactification $\overline{X}.$ We then use the existence of a Shafarevich morphism, due to Bakker--Brunebarbe--Tsimerman \cite{bakker2024linear} in order to deduce that the full group $\mathrm{Inn}(F_n)$ has finite image under the representation.

In our context, a Shafarevich morphism will be a map from $\overline{X}$ to another algebraic variety that contracts a subvariety to a point if and only if the monodromy of the bundle $V$ on this subvariety has finite image. In our setting, the singular fibres will therefore be contracted to a point under the Shafarevich morphism. Since a full fibre of the fibration is contracted to a point, upper semicontinuity of fibre dimension will imply that the generic fibre must also be contracted to a point, proving that the monodromy of $\mathrm{Inn}(F_n)$ is also finite.

\subsection{Wiegold's conjecture}
A celebrated conjecture due to Jim Wiegold is stated as follows
\begin{conjecture}[Wiegold's Conjecture]
    Let $n \geq 3,$ and $S$ be a finite simple group. Consider the set $E_n(S)$ of all normal subgroups $N \lhd F_n$ with quotient $F_n / N \simeq S.$ Then the action of $\mathrm{Out}(F_n)$ on $E_n(S)$ is transitive.
\end{conjecture}
See Lubotzky's survey on the subject \cite{lubotzky2011dynamics}. Lubotzky suggested a weakening of this conjecture, namely that the action does not have any fixed points.
\begin{conjecture}[``Baby'' Wiegold conjecture]
Let $n \geq 3,$ and $S$ a finite simple group. Then there is no characteristic finite-index subgroup $N \leq F_n$ such that $F_n / N \simeq S.$
\end{conjecture}

We note that Coulon--Fournier-Facio have proved \cite{coulon2026infinite} that the Baby Wiegold conjecture is false without the assumption that the simple group $S$ is finite.

As a corollary of our results, already sketched in \cite[Claim 6.13]{lubotzky2011dynamics}, we can prove the following
\begin{corollary}
\label{cor: almost everywhere baby Wiegold}
Let $n \geq 3$, and $\mathbb{G}$ be a connected simple algebraic group over $\mathbb{Z}.$ Then only finitely many finite simple groups of the form $\mathbb{G}(\mathbb{F}_p)/Z(\mathbb{G}(\mathbb{F}_p))$ for prime $p$ can be characteristic quotients of $F_n.$
\end{corollary}
For example, for every $n \geq 3, d \geq 2,$ only finitely many of the groups $\mathrm{PSL}_d(\mathbb{F}_p)$ for primes $p$ can be characteristic quotients of $F_n.$

\begin{remark}
In the similar setting of surface groups, Funar--Lochak \cite{funar2018profinite} proved that $\pi_1(\Sigma_g)$ has infinitely many simple characteristic quotients. They showed this by constructing an infinite sequence of Zariski-dense representations of $\mathrm{Aut}(\pi_1(\Sigma_g))$ into connected simple algebraic groups, such that the image of $\mathrm{Inn}(\pi_1(\Sigma_g))$ has Zariski-dense image. Hence, both the analogue of the Formanek--Zelmanov--Lubotzky, and the analogue of baby Wiegold strongly fail for surface groups.
\end{remark}

\subsection{Structure of the paper}
In $\S$\ref{sec: Killing the unipotent radical} we reduce the proof of Theorem \ref{thm: Representation Baby Wiegold} to the special case where the connected component of the identity of the Zariski-closure of $\rho(\mathrm{Aut}(F_n))$ is semi-simple. In $\S$\ref{sec: Construction of an algebraic surface} we construct the algebraic surface $X$ and corresponding flat vector bundle $V$ over $X,$ as well as the compactification $\overline{X}$ of $X.$ In $\S$\ref{sec: A theorem of Mochizuki} we describe the results of Mochizuki \cite{mochizuki2002asymptotic}, \cite{mochizuki2007twistor} and use them to deduce that the images of proper free factors of $\mathrm{Inn}(F_n)$ under the representation are finite. We use an algebraic version of one of Mochizuki's theorems, and show how to deduce it from the complex analytic version in $\S$\ref{sec: Mochizuki complex to algebraic}, which we recommend skipping on a first read. In $\S$\ref{sec: Shafarevich morphisms} we describe the main result of \cite{bakker2024linear} and deduce that the image of the full subgroup of inner automorphisms is finite.

Section $\S$\ref{sec: Exponentially-growing free group automorphisms} is devoted to the proof of Theorem \ref{thm: McMullen conjecture for exponentially growing automorphisms}, and the deduction of Corollary \ref{cor: Inners are Polynomially Growing}. In $\S$\ref{sec: Baby Wiegold conjecture} we prove Corollary \ref{cor: almost everywhere baby Wiegold}.

\subsection{Acknowledgements}
The author would like to thank Henry Wilton and Alex Lubotzky for motivation in pursuing this problem.

\noindent The author was supported by a C T Taylor Cambridge International Scholarship.

\subsection{AI disclosure}
The author asked ChatGPT to prove that if a representation of $\mathrm{Aut}(F_n)$ has finite image on a co-rank one free factor of $\mathrm{Inn}(F_n)$, then it has finite image on the full subgroup of inner automorphisms. Building on the ideas from \cite{hanany2026relative}, which are based on a result of Boggi--Putman--Salter \cite{boggi2024generating}, ChatGPT suggested the connection to the configuration space of $2$ points in an $n$-punctured sphere, as well as the relation to the Bakker--Brunebarbe--Tsimerman Theorem. Looking through the proof in this case, the author suggested that analogous ideas may work when the monodromy on the singular fibres is virtually unipotent rather than finite. ChatGPT responded with the proof based on Mochizuki's theorems.

The paper was written up by the author without the use of AI, in an attempt to improve the exposition.

\section{Killing the unipotent radical}
\label{sec: Killing the unipotent radical}
Throughout the paper, fix $n \geq 3,$ and $\rho: \mathrm{Aut}(F_n) \to \mathrm{GL}_d(\mathbb{C})$ be a finite-dimensional representation. Let $G$ denote the Zariski closure of $\rho(\mathrm{Aut}(F_n)),$ and let $H$ denote the Zariski closure of $\rho(\mathrm{Inn}(F_n)).$ Since $\mathrm{Inn}(F_n) \lhd \mathrm{Aut}(F_n),$ it follows that $H \lhd G.$ For every algebraic group $K,$ denote by $K^\circ$ the connected component of the identity in $K.$

Dividing by the solvable radical $R(G) \lhd G,$ denote $\overline{G} = G / R(G), \overline{H} = H R(G) / R(G).$ Then $\overline{G}^\circ, \overline{H}^\circ$ are both semi-simple algebraic groups. If the group $\overline{H}^\circ = 1,$ then $H^\circ$ is a solvable algebraic group. Therefore, by \cite[Corollary 5.3]{hanany2026relative}, it follows that $H^\circ$ is a unipotent algebraic group.

It follows that the following theorem is sufficient in proving Theorem \ref{thm: Representation Baby Wiegold}
\begin{theorem}
\label{thm: Semi-simple representation baby Wiegold}
Let $n \geq 3,$ and $\rho: \mathrm{Aut}(F_n) \to \mathrm{GL}_d(\mathbb{C})$ be a finite-dimensional representation. Let $H, G$ denote the Zariski closures of $\rho(\mathrm{Inn}(F_n)), \rho(\mathrm{Aut}(F_n)).$ Assume that the connected component of the identity $G^\circ \leq G$ is semi-simple. Then the image $\rho(\mathrm{Inn}(F_n))$ is finite, or equivalently $H^\circ = 1.$
\end{theorem}

We further reduce the proof to the case $G^\circ = H^\circ$. Let $\mathfrak{h}$ denote the Lie algebra of the connected semi-simple algebraic group $H^\circ.$ The conjugation action of $G$ on $H$ preserves $H^\circ,$ and therefore yields a natural adjoint action on $\mathfrak{h}.$ Let $\sigma: \mathrm{Aut}(F_n) \to \mathrm{Aut}(\mathfrak{h})$ denote this adjoint action. Then a finite-index subgroup of $\sigma(\mathrm{Inn}(F_n))$ is Zariski-dense in $H^\circ,$ and the connected component of the identity in the Zariski-closure of $\sigma(\mathrm{Aut}(F_n))$ is also $H^\circ.$ Hence, the following theorem is also sufficient in proving Theorem \ref{thm: Representation Baby Wiegold}
\begin{theorem}
\label{thm: Semi-simple adjoint representation baby Wiegold}
Let $n \geq 3,$ and $\rho: \mathrm{Aut}(F_n) \to \mathrm{GL}_d(\mathbb{C})$ be a finite-dimensional representation. Let $H, G$ denote the Zariski closures of $\rho(\mathrm{Inn}(F_n)), \rho(\mathrm{Aut}(F_n)).$ Assume that $G^\circ = H^\circ$ is semi-simple. Then $G^\circ = H^\circ = 1.$ 
\end{theorem}

For Sections \ref{sec: Construction of an algebraic surface}-\ref{sec: Shafarevich morphisms} fix a representation $\rho$ of $\mathrm{Aut}(F_n)$ satisfying the hypotheses of Theorem \ref{thm: Semi-simple adjoint representation baby Wiegold}.

\section{Construction of an algebraic surface}
\label{sec: Construction of an algebraic surface}
Let $S \subseteq \mathbb{P}^1$ be a subset of $n$ points. Consider $B = \mathbb{P}^1 - S,$ and let $X = \mathrm{Conf}_2(B) = B \times B - \Delta B$ denote the configuration space of a pair of ordered points in $B.$ Consider a compactification $\overline{X} = \mathrm{Bl}_{\Delta S}(\mathbb{P}^1 \times \mathbb{P}^1)$ of $X$ given by the blow-up of $\mathbb{P}^1 \times \mathbb{P}^1$ at the $n$ points $(s, s), s \in S.$ Denote the boundary divisor $D = \overline{X} - X.$

\begin{remark}
Without the blow-ups, the boundary $\mathbb{P}^1 \times \mathbb{P}^1 - X$ is the union of $n$ vertical lines, $n$ horizontal lines and the diagonal $\Delta \mathbb{P}^1.$ In particular, there are triples of components in this boundary that intersect at a point. Our proof will use the fact that all the singularities of the boundary $\overline{X} - X$ are simple normal crossings, and therefore the blow-ups are needed.
\end{remark}

\begin{definition}
Let $\overline{X}$ be a smooth projective variety, and $D \subseteq \overline{X}$ a divisor in $\overline{X},$ i.e. the union of codimension-$1$ algebraic subvarieties. We say that the pair $(\overline{X}, D)$ is projective log-smooth if all irreducible components of $D$ are smooth, and the intersections between every pair of irreducible components are simple normal crossings.
\end{definition}
In our case $\overline{X}$ is an algebraic surface and $D$ is a union of algebraic curves. The smoothness condition says that every curve in the union is smooth, no three of the curves intersect at a single point, and every intersection point is transversal.
\begin{theorem}
    The pair $(\overline{X}, D)$ is projective log-smooth. There is an algebraic fibration $p: X \to B,$ with the fibre over $z \in B$ isomorphic to $B - \{z\}.$ The projection map extends to a map $p: \overline{X} \to \mathbb{P}^1,$ with generic fibre isomorphic to $\mathbb{P}^1$ and singular fibres over the points $D \subseteq \mathbb{P}^1$ isomorphic to the union of two intersecting copies of $\mathbb{P}^1.$
\end{theorem}
Topologically, this gives the complex points $X(\mathbb{C})$ the structure of a topological fibration over $\Sigma_{0, n}$ with fibres isomorphic to $\Sigma_{0, n + 1}.$
\begin{proof}
    Let $E_{(s, s)}$ denote the exceptional divisor at a point $(s, s), s \in S$. The boundary divisor is
    $$D = S \times \mathbb{P}^1 \sqcup \mathbb{P}^1 \times S \sqcup \Delta \mathbb{P}^1 \sqcup \bigsqcup_{s \in S} E_{(s, s)}.$$
    $D$ is the union of smooth curves. Every intersection point of the form $(s_1, s_2), s_1 \neq s_2$ is a normal intersection. Further intersections are at points on the exceptional divisor $E_{(s, s)}, s \in S,$ and since the three curves $s \times \mathbb{P}^1, \mathbb{P}^1 \times s, \Delta\mathbb{P}^1$ all pass through $(s, s)$ at different slopes, they intersect the exceptional divisor at different points.

    Denote the projection map from $X \subseteq B \times B$ to the second coordinate by $p.$ The projection is surjective, with the fibre over $z \in B$ isomorphic to $(B - \{z\}) \times \{z\} \subseteq X.$ The projection $p$ extends to $p: \overline{X} \to \mathbb{P}^1,$ the fibre over a point $s \in S$ being $(\mathbb{P}^1 \times \{s\}) \sqcup E_{(s, s)}.$
\end{proof}

\begin{corollary}
    The fundamental group of $X(\mathbb{C})$ maps naturally to $\mathrm{Aut}(F_n),$ via an exact sequence
    $$1 \to F_n \to \pi_1(X(\mathbb{C})) \to F_{n-1} \to 1.$$
    In particular, the representation $\rho: \mathrm{Aut}(F_n) \to \mathrm{GL}_d(\mathbb{C})$ induces a flat $d$-dimensional vector bundle structure $V$ on $X(\mathbb{C}).$
\end{corollary}

\begin{proof}
The topological fibration $X(\mathbb{C}) \to \Sigma_{0, n}$ has connected fibres, and the base space $\Sigma_{0, n}$ has trivial second homotopy group. Therefore the long exact homotopy sequence of a fibration has the form
$$1 \to F_n \to \pi_1(X(\mathbb{C})) \to F_{n - 1} \to 1.$$

The normal $F_n$ subgroup yields a homomorphism $\varphi: \pi_1(X(\mathbb{C})) \to \mathrm{Aut}(F_n).$ The composition $\rho \circ \varphi: \pi_1(X(\mathbb{C})) \to \mathrm{GL}_d(\mathbb{C})$ yields a local system on $X(\mathbb{C})$, or equivalently a flat $d$-dimensional vector bundle $V$ on $X.$
\end{proof}

\begin{definition}
    Let $(\overline{X}, D)$ be a projective log-smooth surface. Let $C \subseteq D$ be an irreducible component of $D$. Denote by $T(C) \subseteq \overline{X}$ the tubular neighbourhood of $C(\mathbb{C}) \subseteq \overline{X}(\mathbb{C}).$ Denote by $T^\ast(C) = T(C) \cap X(\mathbb{C}) \subseteq X(\mathbb{C})$ the corresponding neighbourhood of $C$ in $X.$ A \textbf{meridian} around $C$, is the conjugacy class in $\pi_1(X)$ corresponding to a small circle around the curve $C$ in the normal direction to $C \subseteq \overline{X}.$
\end{definition}

\begin{lemma}
    Denote the components of the divisor $D$ by $D = C \cup \bigcup_{i=1}^n C_i.$ Then $T(C)$ has the structure of a disk bundle over the curve $C,$ and $T^\ast(C)$ has the structure of a punctured-disk bundle over the curve $C^\circ = C - C \cap \bigcup_{i=1}^n C_i.$
\end{lemma}
\begin{proof}
See \cite[$\S 9.3.1$]{bakker2024linear}.
\end{proof}

\begin{corollary}
\label{cor: isomorphism types singular fibres}
    For $s \in S,$ we have isomorphisms
    $$\pi_1(T^\ast(\mathbb{P}^1 \times {s})) \simeq F_{n - 1} \times \mathbb{Z}$$
    $$\pi_1(T^\ast(E_{(s, s)})) \simeq F_2 \times \mathbb{Z}$$
\end{corollary}
\begin{proof}
The fibration yields a long exact sequence
$$1 \to \mathbb{Z} \to \pi_1(T^\ast(L_s)) \to F_{n-1} \to 1.$$
This is a central extension, see \cite[$\S 9.3.1$]{bakker2024linear}, and free groups have no non-trivial central extensions, so $\pi_1(T^\ast(L_s)) \simeq F_{n-1} \times \mathbb{Z},$
\end{proof}

The two subgroups $F_{n-1}, F_2 \leq \pi_1(X(\mathbb{C}))$ are both free factors in $F_n,$ and form a cyclic splitting $F_n \simeq F_{n-1} \ast_{\mathbb{Z}} F_2.$

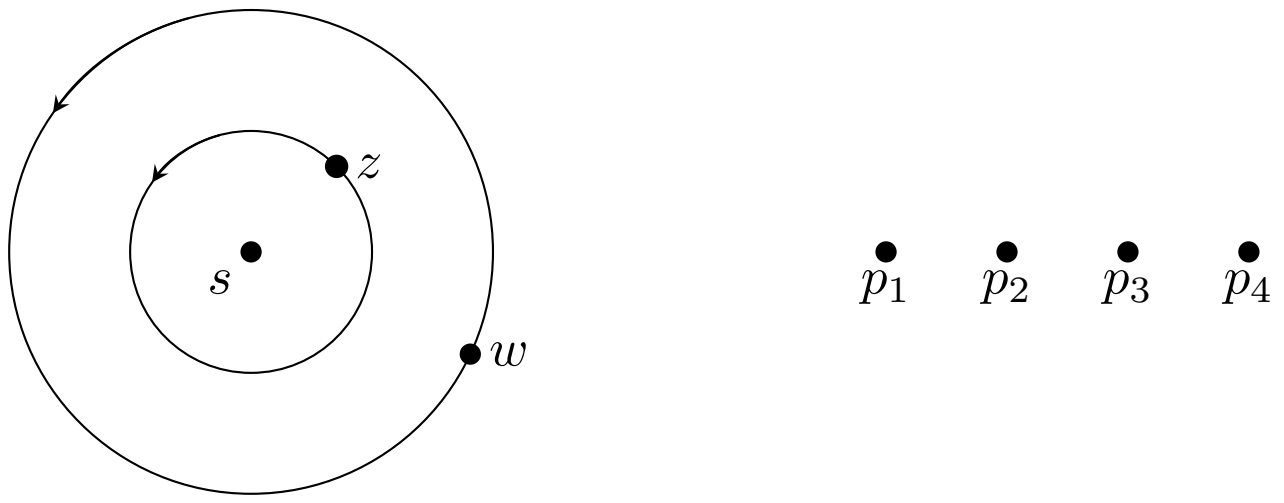
\begin{figure}
\begin{center}
\begin{tikzpicture}[>=stealth]
  \def\FreeRank{5} % Set to any integer n >= 3.
  \def\innerR{0.8}
  \def\outerR{1.6}

  \coordinate (s) at (0,0);
  \coordinate (z) at (45:\innerR);
  \coordinate (w) at (-25:\outerR);

  % The arrows give the counterclockwise orientation of each circle.
  \foreach \r in {\innerR,\outerR} {
    \draw (s) circle[radius=\r cm];
    \draw[->] (105:\r) arc[start angle=105, end angle=145, radius=\r cm];
  }

  \fill (s) circle (2pt) node[below left]  {$s$};
  \fill (w) circle (2pt) node[right] {$w$};
  \fill (z) circle (2.2pt) node[right] {$z$};

  % The other n-1 fixed punctures lie outside both circles.
  \pgfmathtruncatemacro{\last}{\FreeRank-1}
  \foreach \j in {1,...,\last} {
    \fill ({4.2+0.8*(\j-1)},0) circle (2pt) node[below] {$p_{\j}$};
  }
\end{tikzpicture}
\caption{The proof of Lemma \ref{lem: exceptional divisor meridian}}
\label{fig: exceptional divisor meridian}
\end{center}
\end{figure}

\begin{lemma}
\label{lem: exceptional divisor meridian}
Let $s \in S$, and consider the meridians $m_1, m_2$ around the two irreducible components $\mathbb{P}^1 \times \{s\}, E_{(s, s)}$ of the singular fibre above $s$ of $\overline{X}.$ In a smooth fibre of the fibration, let $\delta$ denote the cycle around the moving puncture and the puncture $s$. Then $m_2 m_1^{-1}$ is freely isotopic to $\delta.$
\end{lemma}
\begin{proof}
    Think of $X$ as the configuration space of pairs of points $w, z$ in the $n$-punctured sphere, which we think of as $B \subseteq \mathbb{P}^1_{\mathbb{C}}.$ The projection $p$ forgets the first point $w.$ Imagine the starting point of a curve in $X$ as a configuration where $z, w$ are close to the fixed puncture $s,$ and far away from all other $n - 1$ punctures.
    
    The cycle $\delta$ corresponds to fixing $z$ and rotating $w$ around both $z, s.$ The meridian $m_1$ corresponds to fixing $w$ and rotating $z$ around $s$. The meridian $m_2$ corresponds to fixing the slope quotient of the line between $z, s$ and the line between $w, s$ and rotating both of them around the puncture $s$. Equivalently, we can imagine the traingle $z, w, s$ to have fixed geometry, and rotate it a full circle about the puncture $s.$
    
    Imagine $z$ moving along a very small circle around $s$, and $w$ moving along a slightly larger circle around $s$, see Figure \ref{fig: exceptional divisor meridian}. $m_2$ rotates both points along their corresponding circles around $s$ at the same speed, $\delta$ fixes $s, z$ and rotates $w$ on its circle, and $m_1$ fixes $w$ and rotates $z$ on its circle. Hence the required equality $m_2 = \delta \cdot m_1$
\end{proof}

\begin{proposition}
\label{prop: quasi-unipotent meridians}
The monodromy of the bundle $V$ along meridians around boundary components of $D$ are all quasi-unipotent, i.e. have a unipotent power.
\end{proposition}
\begin{proof}
    The easier case is that of meridians along components that intersect a smooth fibre of the fibration, i.e. a horizontal section of the fibration $\{s \} \times \mathbb{P}^1,$ or the diagonal $\Delta\mathbb{P}^1.$ In these cases, the meridian along the boundary component can be isotoped into a smooth fibre, where it is a small circle around one of the punctures. This is then a primitive element of $\mathrm{Inn}(F_n),$ and therefore has quasi-unipotent image.

    The more interesting case is that of the meridian along an irreducible component of the singular fibres of the fibration. Fix $s \in S$ and let $m_1, m_2$ denote the meridians along the two irreducible components $\mathbb{P}^1 \times \{s\}, E_{(s, s)}$ of the singular fibre, as in Lemma \ref{lem: exceptional divisor meridian}. Hence, choosing appropriate basepoints, $m_2 = \delta m_1.$

    Given a matrix $A \in \mathrm{GL}_d(\mathbb{C})$ the Jordan decomposition gives a unique decomposition $A = SU$ into a pair of commuting matrices $S, U$, with $S$ semisimple and $U$ unipotent. Both of these matrices $S, U$ can be chosen as polynomials in the matrix $A.$ Specifically, if the eigenvalues of $A$ are $\lambda_i$ with multiplicity $m_i,$ and a polynomial $P_S(t)$ is chosen such that $P_S(t) \equiv \lambda_i\ \mathrm{mod} (t - \lambda_i)^{m_i}$, then $S = P_S(A).$ Then $U = S^{-1}A$ can be rewritten as a polynomial in $A$ as $p_S$ is invertible in the algebra $\mathbb{Z}[t]/(p_A(t)),$ with $p_A$ the characteristic polynomial of $A.$

    Let $M_1 = \rho(m_1), M_2 = \rho(m_2)$. $M_1, M_2$ commute and $M_1 M_2^{-1} = M_2^{-1}M_1$ is quasi-unipotent. Choose a sufficiently large power $q$ such that $U = M_2^{-q} M_1^{q}$ is unipotent, and $M_1^q, M_2^q$ are both in the connected component of the identity of the semisimple algebraic group $G.$
    
    Let $M_1 = S_1 U_1, M_2 = S_2 U_2.$ Since $M_1^q = M_2^q U,$ and as $U$ commutes with all the matrices $S_1, S_2, U_1, U_2,$ it follows that $S_1^q = S_2^q, U_1^q = U_2^q U.$ Let $S = S_1^q = S_2^q.$ Since $M_1$ commutes with $F_{n-1}$ and $M_2$ commutes with $F_2,$ it follows that their semisimple parts commute with $F_2, F_{n-1}.$ Therefore $S$ commutes with $F_n.$ Since a finite-index subgroup of $\rho(\mathrm{Inn}(F_n))$ is Zariski-dense in the connected semisimple algebraic group $G^\circ,$ the centralizer of this finite-index subgroup in $G^\circ$ is trivial. But, $S \in G^\circ$ commutes with $\rho(\mathrm{Inn}(F_n)) \cap G^\circ,$ so it follows that $S = 1.$
\end{proof}

\begin{corollary}
\label{cor: virtually unipotent on singular fibres}
    The monodromy of $V$ along the punctured tubular neighbourhood $T^\ast(C)$ of an irreducible component $C$ of a singular fibre of the fibration $p$ is virtually unipotent.
\end{corollary}
\begin{proof}
By Corollary \ref{cor: isomorphism types singular fibres}, the punctured tubular neighbourhood has fundamental group $F \times \mathbb{Z}$ for a proper free factor $F \leq \mathrm{Inn}(F_n).$ Both the meridian and $F$ have virtually unipotent image. Passing to a finite-index subgroup, they both have unipotent image. Since two commuting unipotent subgroups generate a unipotent subgroup - the full punctured tubular neighbourhood has virtually unipotent image. 
\end{proof}

Passing to a normal finite cover $Y \to X,$ we may assume that the monodromies over all boundary components are unipotent. Consider the corresponding branched cover $\overline{Y} \to \overline{X},$ and let $D_Y \subseteq \overline{Y}$ be the pullback of the boundary divisor. We may further assume that the image of the monodromy of the pullback of $V$ to this cover has connected Zariski closure.

\section{Two theorems of Mochizuki}
\label{sec: A theorem of Mochizuki}

The main theorem of this section is the following
\begin{theorem}
\label{thm: finiteness on singular fibres}
Let $s \in S,$ and let $D_1 = E_{(s, s)}, D_2 = \mathbb{P}^1 \times \{s\}$ be the two irreducible components of the singular fibre above $s.$ Then the monodromies of $V$ on $T^\ast(D_1), T^\ast(D_2)$ factor through finite groups.
\end{theorem}

Our proof will require the definition of the weight filtration of the action of a nilpotent linear map $N$ on a vector space $V$. This is a natural filtration of $V$, as in the following lemma, see \cite[Lemma 9.18]{bakker2024linear}, \cite[Proposition 1.6.1]{deligne1980conjecture}
\begin{lemma}
Let $N \in \mathrm{End}(V)$ be a nilpotent linear mapping. Then there is a unique finite increasing filtration $(W_k)_{k \in \mathbb{Z}}$, called the weight filtration of $N$, such that
\begin{enumerate}
    \item For every $k \in \mathbb{Z},$ $W_{k} \subseteq W_{k + 1}.$
    \item For sufficiently large $N \in \mathbb{Z},$ $W_{-N} = 0$ and $W_N = V.$
    \item For every $k \in \mathbb{Z},$ $N(W_k) \subseteq W_{k - 2}.$
    \item For every $k \in \mathbb{Z}_{\geq 0}$ the mapping $N^k: \mathrm{gr}_k(W) = W_k / W_{k-1} \to \mathrm{gr}_{-k}(W) = W_{-k} / W_{-k-1}$ is an isomorphism.
\end{enumerate}
Denote $\mathrm{gr}(W) = \bigoplus_{k \in \mathbb{Z}} \mathrm{gr}_k(W)$, the associated graded of the weight filtration of $N.$
\end{lemma}

Our proof will use the following theorem due to Mochizuki, see \cite[Theorem 19.49]{mochizuki2007twistor}, \cite[Theorem 9.19]{bakker2024linear}.
\begin{definition}
    Let $Y$ be a complex manifold. A divisor $D \subseteq Y$ is the union of a finite number of smooth complex submanifolds of complex codimension $1.$ A divisor is said to have normal crossings if at every point $P \in D$ there is an open neighbourhood $U$ of $P$ in $Y$, a holomorphic chart $f: V \to U$ of $Y$ at $P$, and an integer $1 \leq r \leq \mathrm{dim}_\mathbb{C}(Y)$ such that $f(0) = P$ and $f^{-1}(D \cap U) = \{z \in V| z_1 \cdots z_r = 0\}$. In this case we say that the pair $(Y, D)$ is a complex log-smooth pair. If $Y$ is projective, we say that $(Y, D)$ is a complex projective log-smooth pair.
\end{definition}
\begin{definition}
Let $(\overline{Y}, D_Y)$ be a complex log-smooth pair, and let $Y = \overline{Y} - D_Y.$ Let $V$ be a flat complex vector bundle over $Y$. Let $C \subseteq D_Y$ be an irreducible component of $D_Y,$ and assume that the monodromy $M_C$ of the meridian around $C$ is unipotent. The graded nearby cycle $\mathrm{gr}_C(V)$ is a flat vector bundle on $C^\circ$ obtained by considering the action of $\pi_1(C^\circ) \leq \pi_1(T^\ast(C))$ on the associated graded of the weight filtration induced by $\mathrm{log}(M_C)$
\end{definition}
Here the logarithm of a unipotent matrix is given by the power series $\mathrm{log}(1 + N) = \sum_{k \geq 1} \frac{(-1)^{k + 1}}{k} \cdot N^k$ which has only finitely many non-zero terms.
\begin{theorem}
\label{thm: Mochizuki semisimplicity}
Let $(\overline{Y}, D_Y)$ be a complex projective log-smooth pair, and let $Y = \overline{Y} - D_Y.$ Let $V$ be a flat complex vector bundle over $Y$. Assume that all meridians around the irreducible components of $D_Y$ have unipotent monodromy. Further assume that $V$ is semi-simple. Then the graded nearby cycle $\mathrm{gr}_C(V)$ is semi-simple.
\end{theorem}
In our setting, this theorem implies
\begin{corollary}
\label{cor: graded nearby cycle finiteness}
    Let $C \subseteq D_Y$ be an irreducible component sitting above a singular fibre of the fibration. Then the action of $\pi_1(C^\circ)$ on $\mathrm{gr}_C(V)$ factors through a finite group.
\end{corollary}
\begin{proof}
Denote the graded nearby cycle representation by $\sigma: \pi_1(C^\circ) \to \mathrm{Aut}_\mathbb{C}(W) \simeq \mathrm{GL}_d(\mathbb{C}).$ The image $\sigma(\pi_1(C^\circ))$ is virtually unipotent and semi-simple by Corollary \ref{cor: virtually unipotent on singular fibres}, Theorem \ref{thm: Mochizuki semisimplicity}. Denote the image of the representation by $\Gamma,$ and let $\Gamma_0 \lhd \Gamma$ be a finite-index normal unipotent subgroup. Since $\Gamma_0$ is nilpotent, $W^{\Gamma_0} \neq 0$. By semi-simplicity, this subspace has a $\Gamma$-invariant complement $U$ such that $W^{\Gamma_0} \oplus U = W.$ The action of $\Gamma_0$ on $U$ is also unipotent, and therefore if $U \neq 0,$ then $U^{\Gamma_0} \neq 0,$ in contradiction. Therefore, $W^{\Gamma_0} = W,$ so the action of $\Gamma$ on $W$ factors through the finite group $\Gamma / \Gamma_0.$
\end{proof}
% In particular, for any singular fibre, the meridian around each of the components can be isotoped into the other component. Therefore, its monodromy of the action on the associated graded of the weight flitration 

The second result we will need is also due to Mochizuki, \cite[Theorem 1.2]{mochizuki2002asymptotic}. It is formulated for complex projective manifolds and harmonic vector bundles, and is a local statement at a transversal intersection of two smooth curves. We will state an analogous theorem for algebraic varieties, and prove it follows from Mochizuki's theorem in the following subsection.
\begin{theorem}
\label{thm: Mochizuki two-variable theorem}
Let $(\overline{Y}, D_Y)$ be a complex projective log-smooth surface, and denote $Y = \overline{Y} - D_Y.$ Let $V$ be a semi-simple flat vector bundle over $Y$. Let $p \in D$ be an intersection point of two irreducible components $D_1, D_2 \subseteq D.$ Assume that the meridians around $D_1, D_2$ have unipotent monodromy $T_i$, and let $N_i = \mathrm{log}(T_i).$

Denote the weight filtrations of $N_1, N_2, N_1 + N_2$ on $V$ by $W^{(1)}, W^{(2)}, W^{(12)}.$ $N_1, N_2$ commute and therefore each acts on the weight filtration of the others. Then for every $a, b \in \mathbb{Z},$
$$\mathrm{Im}\left((W^{(12)})_{a + b} \cap W^{(1)}_a \longrightarrow W^{(1)}_a/W^{(1)}_{a-1}\right) = W_b\left(N_2|_{W^{(1)}_a/W^{(1)}_{a-1}}\right),$$
where the latter denotes the weight filtration of the operator $N_2$ on the quotient space $W^{(1)}_a/W^{(1)}_{a-1}.$
\end{theorem}

Using these two theorems, we are ready to prove Theorem \ref{thm: finiteness on singular fibres}
\begin{proof}[Proof of Theorem \ref{thm: finiteness on singular fibres}]
By Corollary \ref{cor: graded nearby cycle finiteness}, the graded nearby cycle at $D_1, D_2$ has finite monodromy. Let $U = \mathrm{gr}_{D_1}(V).$ The meridian along $D_2$ can be isotoped into the curve $D_1^\circ,$ and therefore has finite monodromy on $U.$

Let $T_1, T_2$ denote the monodromies of the meridians of $D_1, D_2$ on $V$. Choose a sufficiently large power $q$ such that $T_1^q, T_2^q$ are the monodromies of lifts to the cover $Y$ of these meridians. In particular, $T_1^q, T_2^q$ are unipotent. Let $N_1 = \mathrm{log}(T_1^q), N_2 = \mathrm{log}(T_2^q).$ Since $T_2$ has finite monodromy on $U,$ it follows that $N_2 = 0$ on $U.$

Let $W^{(1)}, W^{(2)}, W^{(12)}$ denote the weight filtrations of $N_1, N_2, N_1 + N_2$ on $V.$
By Theorem \ref{thm: Mochizuki two-variable theorem}, since $N_2 = 0$ on $W^{(1)}_a/W^{(1)}_{a-1},$
$$\mathrm{Im}\left((W^{(12)})_{a - 1} \cap W^{(1)}_a \longrightarrow W^{(1)}_a/W^{(1)}_{a-1}\right) = 0,$$
$$\mathrm{Im}\left((W^{(12)})_{a} \cap W^{(1)}_a \longrightarrow W^{(1)}_a/W^{(1)}_{a-1}\right) = {W^{(1)}_a/W^{(1)}_{a-1}}.$$
The former equality implies $W^{(12)}_{a - 1} \subseteq W^{(1)}_{a - 1}$ and the latter implies $W^{(1)}_a \subseteq W^{(12)}_a.$ Therefore $W^{(1)} = W^{(12)}.$ By symmetry, $W^{(2)} = W^{(12)}.$ Denote this fixed filtration by $W = W^{(1)} = W^{(2)}.$

By Corollary \ref{cor: isomorphism types singular fibres} $\pi_1(T^\ast(D_1)) \simeq F_2 \times \mathbb{Z}, \pi_1(T^\ast(D_2) \simeq F_{n-1} \times \mathbb{Z}.$ Therefore, $F_2$ preserves the weight filtration $W^{(1)}$ and $F_{n-1}$ preserves the weight filtration $W^{(2)}.$ It follows that $F_n$ preserves the weight filtration $W.$ Since its action on $V$ is semi-simple, it follows that $V \simeq \mathrm{gr}_W(V) = U$ as a $\pi_1(X)$-representation. Hence the monodromies of the punctured tubular neighbourhoods around $D_1, D_2$ are finite.
\end{proof}

\subsection{Mochizuki's result for algebraic varieties}
\label{sec: Mochizuki complex to algebraic}
In this subsection we will prove Theorem \ref{thm: Mochizuki two-variable theorem}. We will first require some preliminaries on flat holomorphic vector bundles, following \cite[$\S7.3$]{bakker2024linear}.

Let $E$ be a smooth complex-valued vector bundle on a complex manifold $X,$ equipped with a flat connection $\nabla.$ A hermitian metric $h$ on $E$ is a smoothly varying positive-definite hermitian inner product on the fibres of $E.$

Such a hermitian metric $h$ yields a canonical decomposition $\nabla = \nabla_u + \Psi,$ where $\nabla_u$ is unitary relative to $h$, and $\Psi$ is self-adjoint when substituting a real-valued tangent vector. These are one-form valued endomorphisms of $E.$

We can then decompose them into holomorphic and anti-holomorphic parts
$\nabla_u = \partial_E + \overline{\partial_E}, \Psi = \theta + \theta^\ast$

\begin{definition}
Let $X$ be a complex manifold, $E$ a smooth complex-valued vector bundle equipped with a flat connection $\nabla.$
\begin{enumerate}
    \item A hermitian metric $h$ on $X$ is pluriharmonic if $(\overline{\partial_E} + \theta)^2 = 0)$ as an $\mathrm{End}(E)$-valued $2$-form.
    \item A harmonic bundle $(E, \nabla, h)$ on $X$ is a smooth complex-valued flat vector bundle equipped with a pluriharmonic metric $h.$
    \item A Higgs bundle $(E, \overline{\partial_E}, \theta)$ on a complex manifold $X,$ is a holomorphic vector bundle $(E, \overline{\partial_E}),$ and a holomorphic $\mathrm{End}(E)$-valued one-form $\theta$ (i.e. $\overline{\partial_E}\theta = 0$), satisfying $\theta \wedge \theta = 0.$
\end{enumerate}
\end{definition}
\begin{remark}
    Given a harmonic bundle $(E, \nabla, h)$ on $X,$ the triple $(E, \overline{\partial_E}, \theta)$ defines a Higgs bundle on $X.$
\end{remark}

\begin{definition}
\begin{enumerate}
    \item A pair $(\overline{X}, D)$ is called a projective log-smooth pair, if $\overline{X}$ is a smooth projective complex manifold, and $D \subseteq \overline{X}$ is the union of codimension-one holomorphic subvarieties with simple normal crossings. At points of $D,$ locally up to a holomorphic map, $D \subseteq \overline{X}$ looks like the zero-set of $z_1 \cdots z_\ell = 0$ in an open subset of $\mathbb{C}^n.$
    \item Let $(\overline{X}, D)$ be a projective log-smooth pair, and $X = \overline{X} - D.$ A one-form on an open subset $U \subseteq X$ is logarithmic if after choosing a chart of the form $z_1 \cdots z_\ell = 0$ in $\mathbb{C}^n$ at the intersections $U \cap D$, the one-form is a linear combination of $(\frac{dz_i}{z_i})_{1 \leq i \leq \ell}, (dz_i)_{\ell + 1 \leq i \leq n}$ with smooth functions as coefficients. This gives a sub-sheaf $\Omega_X^1(\mathrm{log}(D)) \leq \Omega_X^1.$
\end{enumerate}
\end{definition}

A logarithmic one-form in local coordinates takes the form $\sum_{i=1}^\ell A_i(z) \cdot \frac{dz_i}{z_i} + \sum_{i=\ell + 1}^n B_i(z) \cdot dz_i.$ Its \textit{residue} at $z_1 = 0$ is the function $A_1(z)|_{z_1 = 0}.$ An $\mathrm{End}(E)$-valued one-form has residues that are $\mathrm{End}(E)$-valued forms on $D.$

\begin{definition}
\begin{enumerate}
    \item Let $(\overline{X}, D)$ be a projective log-smooth pair, and $X = \overline{X} - D.$ A harmonic bundle on $X$ is called tame if its Higgs bundle structure admits a holomorphic logarithmic extension to the boundary $D,$ i.e. an extension $\overline{\theta} \in \mathrm{End}(E) \otimes \Omega_X^1(\mathrm{log}(D))$ of $\theta.$
    \item A tame harmonic bundle is purely imaginary if the residues of the logarithmic extension of the Higgs bundle structure have purely imaginary eigenvalues.
    \item A tame harmonic bundle is nilpotent if the residues of the logarithmic extension of the Higgs bundle structure are nilpotent linear maps.
\end{enumerate}
\end{definition}
These definitions are independent of the choices of compactification and extension, see \cite[$\S$7.3]{bakker2024linear}.

The final notion that will play a part in the proof is that of a parabolic structure. We refer to \cite[$\S$2.1, Definition 2.2, Theorem 2.11]{brunebarbe2017semi} for a detailed definition.
\begin{definition}
    Let $(\overline{X}, D)$ be a projective log-smooth pair, and let $D = \bigcup_{i=1}^m D_i$ be the union of smooth divisors with normal crossings. Let $X = \overline{X} - D,$ and let $E$ be a flat holomorphic vector bundle on $X$. Let $\mathcal{E}$ denote the corresponding sheaf of meromorphic sections of $E,$ holomorphic on $X$ and with at most a finite-order pole at $D$. A parabolic structure on $E$ is a filtration $(\mathcal{E}^{\alpha})_{\alpha \in \mathbb{R}^m}$ of $\mathcal{E}$ satisfying the following properties.
    \begin{enumerate}
        \item $\mathcal{E}^{\alpha}$ is an $\mathcal{O}_X$-module.
        \item If $\forall i,\ \alpha_i \geq \beta_i,$ then $\mathcal{E}^{\alpha} \subseteq \mathcal{E}^{\beta}.$
        \item $(\mathcal{E}^{\alpha})_{\alpha \in \mathbb{R}^m}$ exhaust $\mathcal{E}.$
        \item If $\beta = \alpha + e_i,$ then $\mathcal{E}^{\beta} = \mathcal{E}^{\alpha} \otimes \mathcal{O}_X(D_i)$
        \item For every $\alpha \in \mathbb{R}^m$ there is an $\varepsilon > 0$ such that whenever $\beta \in \mathbb{R}^m$ satisfies $\alpha_i - \varepsilon < \beta_i \leq \alpha_i,$ then $\mathcal{E}^\beta = \mathcal{E}^{\alpha}.$
    \end{enumerate}
    The parabolic structure is called trivial if the only jumps in the filtration occur at integer points.
\end{definition}

A tame harmonic bundle yields a parabolic structure as follows
\begin{definition}
    Let $(\overline{X}, D)$ be a projective log-smooth pair, and let $X = \overline{X} - D.$ A section $s$ of a flat holomorphic vector bundle $E$ on $X$ has growth type bigger than $\alpha$ if at any point $P \in D,$ and a local coordinate system such that $D$ has the form $z_1 \cdots z_\ell = 0,$ the section $s$ satisfies
    $$\lVert s(z)\rVert_{h} \leq C \cdot \prod_{i=1}^\ell |z_i|^{\alpha_i - \varepsilon}$$
    for some $C, \varepsilon > 0.$
\end{definition}
These then define a parabolic structure on $E,$ by the set of sections with growth type bigger than $\alpha.$

We are now ready to state the results which will be combined to obtain Theorem \ref{thm: Mochizuki two-variable theorem}. The following is \cite[Theorem 1.1]{mochizuki2007twistor}
\begin{theorem}
\label{thm: Mochizuki tame purely imaginary}
    Let $\overline{X}$ be a smooth projective algebraic variety over $\mathbb{C}.$ Let $D \subseteq \overline{X}$ be a union of smooth divisors with normal crossings. Let $X = \overline{X} - D,$ and let $E$ be a flat vector bundle over $X.$ Let $E_\mathbb{C}$ denote the corresponding flat holomorphic vector bundle over the complex manifold $X(\mathbb{C}).$ The monodromy representation of $E$ is semi-simple if and only if $E_{\mathbb{C}}$ admits a tame purely imaginary pluriharmonic metric $h.$
\end{theorem}
The following is \cite[Theorem 7.7 (2)(b)]{bakker2024linear}
\begin{theorem}
\label{thm: Mochizuki trivial parabolic positive eigenvalues}
    Let $(\overline{X}, D)$ be a projective log-smooth pair, and let $X = \overline{X} - D.$ A tame harmonic bundle $(E, \theta, h)$ on $X$ has trivial parabolic structure, if and only if the monodromy of the meridians around the components of $D$ have positive real eigenvalues.
\end{theorem}
The following is \cite[Proposition 7.12]{bakker2024linear}
\begin{proposition}
\label{prop: Mochizuki nilpotent absolute value one}
    Let $(\overline{X}, D)$ be a projective log-smooth pair, and let $X = \overline{X} - D.$ Let $(E, \theta, h)$ be a purely imaginary tame harmonic bundle on $X$. Then the bundle is nilpotent if and only if the monodromy of the meridians around the components of $D$ have eigenvalues of absolute value one.
\end{proposition}

Finally, the statement of \cite[Theorem 1.2]{mochizuki2002asymptotic} is as follows
\begin{theorem}
\label{thm: Mochizuki complex version two-variable theorem}
    Let $X = \mathbb{D}^2 \times \mathbb{D}^2,$ and $D = \{0\} \times \mathbb{D}^2 \cup \mathbb{D}^2 \times \{0\}.$ Let $E$ be a tame nilpotent harmonic bundle with trivial parabolic structure on $U = X - D.$ Let $T_1, T_2$ be the monodromies of the meridians of the two components, and let $N_1 = \mathrm{log}(T_1), N_2 = \mathrm{log}(T_2).$ Let $W^{(1)}, W^{(2)},W^{(12)}$ denote the weight filtrations of $N_1, N_2, N_1 + N_2.$ Then for every $a, b \in \mathbb{Z},$
    $$\mathrm{Im}\left((W^{(12)})_{a + b} \cap W^{(1)}_a \longrightarrow W^{(1)}_a/W^{(1)}_{a-1}\right) = W_b\left(N_2|_{W^{(1)}_a/W^{(1)}_{a-1}}\right).$$
\end{theorem}

We can now put all of these ingredients together and prove Theorem \ref{thm: Mochizuki two-variable theorem}.
\begin{proof}[Proof of Theorem \ref{thm: Mochizuki two-variable theorem}]
Considering the complex points of these algebraic varietie, we obtain a complex log-projective pair and a flat holomorphic vector bundle. By Theorem \ref{thm: Mochizuki tame purely imaginary}, this flat vector bundle has a purely imagniary tame pluriharmonic bundle structure. Since the meridians have unipotent monodromy, Theorem \ref{thm: Mochizuki trivial parabolic positive eigenvalues} and Proposition \ref{prop: Mochizuki nilpotent absolute value one} imply this structure is nilpotent and has trivial parabolic strucutre. The statement now follows directly from Theorem \ref{thm: Mochizuki complex version two-variable theorem}.
\end{proof}

\section{Shafarevich morphisms}
\label{sec: Shafarevich morphisms}
Passing to the cover $Y$ of $X,$ it follows from Theorem \ref{thm: finiteness on singular fibres} that the monodromy of the meridians about the boundary components are all trivial. Therefore the vector bundle $V$ extends naturally to the compactification $\overline{Y}$ of $Y$. We will now use the main result of Bakker-Brunebarbe--Tsimerman \cite[Theorem 1.3]{bakker2024linear}, see also \cite[Definition 9.33]{bakker2024linear} and the discussion thereafter, regarding the existence of Shafarevich morphisms.
\begin{theorem}
\label{thm: existence of Shafarevich morphisms}
Let $\overline{Y}$ be a smooth projective variety, and let $V$ be a flat vector bundle on $\overline{Y}.$ Then there is a projective variety $Z$ and a morphism $\beta: \overline{Y} \to Z$ satisfying the following properties:
\begin{enumerate}
    \item The morphism $\beta$ is dominant.
    \item A subvariety $W \subseteq \overline{Y}$ is contracted to a point under $\beta$ if and only if the monodromy of $V$ on $W$ is finite.
\end{enumerate}
\end{theorem}

We remind the reader of the following wonderful fact from classical algebraic geometry
\begin{proposition}[Upper semi-continuity of fibre dimension]
    Let $f: A \to B$ be a dominant morphism of projective varieties. Then the function $B \to \mathbb{N}$ given by $b \mapsto \mathrm{dim}(f^{-1}(b))$ is upper semi-continuous.
\end{proposition}

We are now ready to prove Theorem \ref{thm: Semi-simple adjoint representation baby Wiegold}.
\begin{proof}[Proof of Theorem \ref{thm: Semi-simple adjoint representation baby Wiegold}]
    As before, by Theorem \ref{thm: finiteness on singular fibres}, the bundle $V$ extends to the compactification $\overline{Y}.$ By Theorem \ref{thm: existence of Shafarevich morphisms}, there is a dominant Shafarevich morphism $\beta: \overline{Y} \to Z,$ contracting exactly the subvarieties with finite monodromy.

    Theorem \ref{thm: finiteness on singular fibres} then implies that the singular fibres of the fibration $p_{\overline{Y}}: \overline{Y} \to \overline{X} \to \mathbb{P}^1$ are contracted under $\beta$ to a finite set of points.

    Consider the algebraic morphism $\overline{Y} \overset{(p_{\overline{Y}}, \beta)}{\longrightarrow} \mathbb{P}^1 \times Z,$ and let $W$ denote its closed image. The projection to the first coordinate $W \to \mathbb{P}^1$ is a dominant morphism of projective varieties. The pre-image of every point $s \in S$ is finite, and so has dimension $0.$ By upper semi-continuity, the dimension of a generic fibre is also $0.$ Therefore, a generic fibre of $p_{\overline{Y}}$ also has finite $V$-monodromy. The generic fibre has fundamental group $F_n,$ and so the image under $\rho$ of $\mathrm{Inn}(F_n)$ is finite.
\end{proof}

\section{Exponentially-growing free group automorphisms}
\label{sec: Exponentially-growing free group automorphisms}
In this section, we will use Liu's \cite{liu2020virtual} and Hadari's \cite{hadari2020homological} theorems in order to deduce Theorem \ref{thm: McMullen conjecture for exponentially growing automorphisms}. Our methods will be very similar to the proof of conjugacy separability of exponentially growing free-by-cyclic groups \cite[$\S 8$]{dahmani2025free}.

\begin{remark}
    Our proof of Theorem \ref{thm: McMullen conjecture for exponentially growing automorphisms} is based in its core on a classification of hyperbolic hyperbolic-by-cyclic groups, and hence on the deep theory of JSJ decompositions of hyperbolic groups, see for instance \cite{paulin1991outer}, \cite{rips1997cyclic}, \cite{bowditch1998cut}, \cite{guirardel2017jsj}. It is possible to replace this argument with an argument that is based on the train-track theory of free group automorphisms \cite{bestvina1992train}, \cite{handel2020subgroup}. The main idea would be to consider an exponentially growing stratum of the train track, and divide into the cases where this stratum is geometric or non-geometric. In the former case after dividing by sufficiently deep finite-index subgroups of the non-attracting subgroup system, we would obtain a hyperbolic virtually free-by-cyclic group, and in the latter we would obtain a hyperbolic $3$-manifold group. Therefore we could once again deduce the theorem from Liu and Hadari's results \cite{liu2020virtual}, \cite{hadari2020homological}.
\end{remark}

The following are \cite[Theorem 1.2]{liu2020virtual}, \cite[Theorem 1.4]{hadari2020homological}
\begin{theorem}
\label{thm: Liu McMullen conjecture}
    Let $g \geq 2,$ and $\varphi \in \mathrm{Out}(\pi_1(\Sigma_g)) \simeq \mathrm{MCG}(\Sigma_g)$ be a pseudo-Anosov mapping class. Then there is a finite-index characteristic subgroup $K \leq \pi_1(\Sigma_g)$ such that the action of $\varphi$ on $H^1(K, \mathbb{Q})$ has an eigenvalue off the unit circle.
\end{theorem}
\begin{theorem}
\label{thm: Hadari McMullen conjecture}
    Let $n \geq 2,$ and $\varphi \in \mathrm{Out}(F_n)$ be a fully irreducible automorphism. Then there is a finite-index characteristic subgroup $K \leq F_n$ such that the action of $\varphi$ on $H^1(K, \mathbb{Q})$ has an eigenvalue off the unit circle.
\end{theorem}

The following lemma has appeared in \cite[Remark 4.6]{hanany2026regularity}, but is included here for completeness
\begin{lemma}
\label{lem: hyperbolic free-by-cyclic McMullen conjecture}
Let $n \geq 2,$ and $\varphi \in \mathrm{Out}(F_n)$ be a free group automorphism. Assume that $\Gamma = F \rtimes_{\varphi} \mathbb{Z}$ is a hyperbolic free-by-cyclic group. Then there is a finite-index characteristic subgroup $K \leq F$ such that the action of $\varphi$ on $H^1(K, \mathbb{Q})$ has an eigenvalue off the unit circle.
\end{lemma}
\begin{proof}
Firstly, note that $\varphi$ satisfies the conclusion of the theorem if and only if some non-trivial power of $\varphi$ satisfies the conclusion of the theorem. Therefore we may freely pass to power of $\varphi$ without loss of generality. Further, note that if the result holds for a finite-index subgroup $K \leq F,$ then it remains true after taking a deeper finite-index subgroup.

Since the free-by-cyclic group $\Gamma$ is hyperbolic, the outer automorphism $\varphi$ is atoroidal. In fact, these two properties are equivalent, see \cite[Theorem 1.2]{brinkmann2000hyperbolic}, but we will not need this for the proof. We proceed by induction on the rank $n,$ proving that an atoriodal free-group outer automorphism satisfies the result of the lemma.

If $\varphi$ is fully irreducible, the theorem follows from Theorem \ref{thm: Hadari McMullen conjecture}. Otherwise, after passing to a power of $\varphi,$ there is a non-trivial preserved proper free factor $H \overset{\ast}{\leq} F.$ If $\mathrm{rank}(H) = 1,$ then $\varphi$ is not atoroidal, so $\mathrm{rank}(H) \geq 2.$ Restricting $\varphi$ to $H,$ we obtain by the induction hypothesis a finite-index characteristic subgroup $K_H \leq H$ with homological eigenvalue off the unit circle. Choose a finite-index characteristic subgroup $K \leq F$ such that $K \cap H \leq K_H.$ $K \cap H \overset{\ast}{\leq} K$ is $\varphi$-preserved and has a homological eigenvalue off the unit circle, and therefore the same is true of $K.$
\end{proof}

\begin{proof}[Proof of Theorem \ref{thm: McMullen conjecture for exponentially growing automorphisms}]
We follow the proof of \cite[Proposition 8.2]{dahmani2025free}. By \cite{ghosh2023relative}, \cite{dahmani2022relative} there is a collection of finitely-generated subgroups $L_i \leq F_n, i \in I$ preserved by sufficiently large powers $\varphi^{n_i}$ of $\varphi$, such that $\Gamma = F_n \rtimes_\varphi \mathbb{Z}$ is hyperbolic relative to the collection of subgroups $L_i \rtimes_{\varphi^{n_i}} \mathbb{Z}.$ As this is a malnormal sequence of subgroups of $\Gamma$, if $J_i = \{0, 1, \dots, n_i - 1\},$ then $(\varphi^j(L_i))_{i \in I, j \in J_i}$ is a malnormal sequence of subgroups of $F_n$.

By the relatively hyperbolic Dehn-filling theorem \cite{osin2007peripheral}, \cite{groves2008dehn}, one may choose sufficiently deep finite-index subgroups $K_i \lhd L_i$ such that $\Gamma_0 = \Gamma / \langle\langle (K_i)_{i \in I} \rangle\rangle_\Gamma$ is hyperbolic relative to the collection $((L_i / K_i) \rtimes \mathbb{Z})_{i \in I},$ and $G_0 = F / \langle\langle (\varphi^j(K_i))_{i \in I, j \in J_i} \rangle\rangle_F$ is hyperbolic relative to the collection $(L_i / \varphi^j(K_i))_{i \in I, j \in J_i}$. The peripheral subgroups are virtually cyclic in the former case, and cyclic in the latter case, and therefore both quotient groups are hyperbolic. It follows that $\Gamma_0$ is simultaneously hyperbolic and hyperbolic-by-cyclic.

% The finitely generated subgroups $L_i$ of $F_n$ are all virtual retracts by Marshall Hall's theorem \cite{marshall1949coset}. In particular, they are closed in the profinite topology. Hence, there is a finite-index characteristic subgroup $K \leq F_n$ such that $\forall i \in I, j \in J_i, K \cap L_i \leq \varphi^j(K_i).$ Replacing $K_i$ by $K \cap L_i$, the group $\Gamma_0$ is still hyperbolic and hyperbolic-by-cyclic.

By \cite[Proposition 5.2]{dahmani2025hyperbolic}, the group $G_0$ has a finite-index characteristic subgroup $G_1$ which is a free product of free and surface groups. Assume at first that there is at least one surface factor $S$ in this free product decomposition. The automorphism of $G_1$ induced by $\varphi$ must permute the conjugacy classes of the freely indecomposable factors of its Grushko decomposition. Hence a power of $\varphi$ must preserve the conjugacy class of each surface free factor. Therefore, after conjugating, the induced automorphism of $S$ must be atoriodal, and therefore it is pseudo-Anosov, otherwise $G_1$ contains a copy of $\mathbb{Z}^2.$ By Theorem \ref{thm: Liu McMullen conjecture}, there is a finite-index subgroup of $S$ such that $\varphi$ has a homological eigenvalue off the unit circle. As the surface subgroup $S$ is a retract of $G_1,$ there is a corresponding finite-index subgroup of $G_1,$ and therefore a corresponding finite-index subgroup of $F_n$ has a homological eigenvalue off the unit circle.

Otherwise, we may assume that there are no surface factors, and therefore the group $G_0$ is virtually free-by-cyclic and hyperbolic. By Lemma \ref{lem: hyperbolic free-by-cyclic McMullen conjecture} there is a finite-index subgroup having a $\varphi$-homological eigenvalue off the unit circle. Lifting back to $F_n,$ the claim follows.
\end{proof}

We can now deduce Corollary \ref{cor: Inners are Polynomially Growing}.
\begin{proof}[Proof of Corollary \ref{cor: Inners are Polynomially Growing}]
Let $\alpha: \mathrm{Aut}(F_n) \to \mathrm{Out}(F_m)$ be a homomorphism. Let $g \in \mathrm{Inn}(F_n).$ Assume that $\varphi = \alpha(g)$ is exponentially growing. By Theorem \ref{thm: McMullen conjecture for exponentially growing automorphisms}, there is a finite-index characteristic subgroup $K \leq F_m$ such that the action of $\varphi$ on $H^1(K, \mathbb{Q})$ has an eigenvalue off the unit circle. Consider the representation $\rho: \mathrm{Aut}(F_n) \to \mathrm{Out}(F_m) \to \mathrm{Aut}(H^1(K, \mathbb{Q})),$ then $\rho(g)$ has an eigenvalue off the unit circle. However, by Theorem \ref{thm: Representation Baby Wiegold}, the image $\rho(\mathrm{Inn}(F_n))$ is virtually unipotent. Therefore all eigenvalues of $\rho(g)$ are roots of unity, in contradiction.
\end{proof}

\section{Baby Wiegold conjecture}
\label{sec: Baby Wiegold conjecture}
In this section we prove Corollary \ref{cor: almost everywhere baby Wiegold}. Our proof will follow the ideas of \cite[$\S 2.3$]{koberda2026linearity}.
\begin{proof}[Proof of Corollary \ref{cor: almost everywhere baby Wiegold}]
    Assume by contradiction that there is an infinite sequence
    $$\varphi_k: F_n \to G_k = \mathbb{G}(\mathbb{F}_{p_k}) / Z(\mathbb{G}(\mathbb{F}_{p_k}))$$
    of characteristic quotients of $F_n.$ Each such quotient yields a corresponding quotient $\psi_k: \mathrm{Aut}(F_n) \to \mathrm{Aut}(G_k).$ The group $\mathrm{Out}(G_k)$ is generated by diagonal automorphisms, field automorphisms and diagram automorphisms. In particular, as the prime fields $\mathbb{F}_p$ have no field automorphisms, the cardinality of the outer automorphism group is bounded. Therefore, there is a fixed finite-index subgroup $\Gamma \leq \mathrm{Aut}(F_n),$ such that the images of all the homomorphisms $\psi_k|_{\Gamma}$ land in the subgroup of inner automorphisms $\mathrm{Inn}(G_k) \simeq G_k.$ Since the groups $\mathrm{Out}(G_k)$ are solvable, and the groups $G_k$ are non-abelian simple for large enough $k$, all but finitely many of the homomorphisms $\Gamma \cap \mathrm{Inn}(F_n) \to G_k$ are surjective. Removing this finite set, we assume that all of the homomorphisms are surjective.

    Choose a non-principal ultrafilter $\omega$ on $\mathbb{N}$, and consider the map to the ultraproduct
    $$\Gamma \to \prod G_k / \sim_{\omega}.$$
    By \cite[Lemma 2.8]{koberda2026linearity}, this ultraproduct is linear. In fact, each of the groups $G_k$ embeds in a linear group $\mathrm{GL}_N(\mathbb{F}_{p_k})$ for some fixed $N$ depending only on $\mathbb{G}.$ Hence, the group $\Gamma$ maps to the linear group $\mathrm{GL}_N(\mathbb{K})$ for the ultraproduct field $\mathbb{K} = \prod \mathbb{F}_{p_k} / \sim_\omega.$ Since the ultrafilter $\omega$ is non-principal and the characteristics of $\mathbb{F}_{p_k}$ tend to infinity, the field $\mathbb{K}$ has characteristic zero. Let $\rho: \Gamma \to \mathrm{GL}_N(\mathbb{K})$ denote this representation.
    
    The set of coordinates of all matrices $\rho(\gamma), \gamma \in \Gamma$ is a finite set, and let $\mathbb{L} \subseteq \mathbb{K}$ denote the subfield generated by them. Then the image of $\rho$ is contained in $\mathrm{GL}_N(\mathbb{L}).$ As a finitely generated field over the rationals, $\mathbb{L}$ embeds in the complex numbers $\mathbb{C}.$ Inducing the representation from $\Gamma$ to $\mathrm{Aut}(F_n),$ we obtain a complex representation $\tilde{\rho}: \mathrm{Aut}(F_n) \to \mathrm{GL}_{N \cdot [\mathrm{Aut}(F_n): \Gamma]}(\mathbb{C}).$

    By Theorem \ref{thm: Representation Baby Wiegold}, the image $\tilde{\rho}(\mathrm{Inn}(F_n))$ is virtually unipotent. In particular, the image $\rho(\Gamma \cap \mathrm{Inn}(F_n))$ is virtually unipotent. In particular, this image is virtually nilpotent. It follows that a finite-index subgroup $\Lambda \leq \Gamma \leq \mathrm{Inn}(F_n)$ has nilpotent image under $\rho.$ Assume that the $\ell^{\mathrm{th}}$-term of the lower central series of $\rho(\Lambda)$ is trivial. Assume without loss of generality that $\Lambda \lhd \mathrm{Inn}(F_n).$ The maps $\varphi_k|_\Lambda: \Lambda \to G_k$ have normal image in the finite simple group $G_k,$ and of index at most $[\mathrm{Inn}(F_n): \Lambda].$ Therefore all but finitely many of them are surjective. Therefore, the $\ell^\mathrm{th}$-term of the lower central series $\gamma_\ell(\Lambda)$ also surjects $G_k$ for all but finitely many $k.$ On the other hand, the image of $\gamma_\ell(\Lambda)$ under $\rho$ is trivial, in contradiction to the fact that $\omega$ is non-principal.
\end{proof}

\begin{remark}
    A similar proof, using \cite[Lemma 2.8]{koberda2026linearity}, would show that given a rank bound $d,$ there cannot be an infinite sequence of finite simple characteristic quotients of $F_n$, all of Lie type and of rank at most $d,$ and with infinitely many different field characteristics.
\end{remark}

\footnotesize
\bibliographystyle{alpha}
\bibliography{bibli}
\vspace{0.5cm}

\vspace{0.5cm}

\noindent{\textsc{DPMMS, Centre for Mathematical Sciences, Wilberforce Road, Cambridge, CB3 0WB, UK}}

\noindent{\textit{Email address:} \texttt{lh917@cam.ac.uk}}

\end{document}